\documentclass[11pt]{article}
\usepackage[T1]{fontenc}
\usepackage{lmodern}
\usepackage[a4paper,margin=27mm]{geometry}
\usepackage{amsmath,amssymb,amsthm,mathtools,microtype,booktabs,array}
\usepackage{needspace}
\usepackage[hidelinks]{hyperref}
\hypersetup{pdftitle={Algebraic and combinatorial proofs of Berkovich and Uncu's conjecture on Capparelli partition inequalities},
pdfauthor={Olivia X. M. Yao},
pdfsubject={Two proofs of Berkovich and Uncu's Conjecture 5.1},
pdfkeywords={partitions, Capparelli identities, coefficientwise inequalities, bijections, Gaussian coefficients}}
\numberwithin{equation}{section}
\newtheorem{theorem}{Theorem}[section]
\newtheorem{lemma}[theorem]{Lemma}
\newtheorem{conjecture}[theorem]{Conjecture}
\newtheorem{corollary}[theorem]{Corollary}
\theoremstyle{definition}

\newtheorem{example}[theorem]{Example}
\theoremstyle{remark}

\newcommand{\qb}[3]{\genfrac{[}{]}{0pt}{}{#1}{#2}_{#3}}
\newcommand{\qm}[3]{\genfrac{[}{]}{0pt}{}{#1}{#2}_{#3}}
\newcommand{\NN}{\mathbb Z_{\ge0}}
\newcommand{\pos}{\succeq}
\newcommand{\cA}{\mathcal A}
\newcommand{\cD}{\mathcal D}
\newcommand{\R}{\mathcal R}
\newcommand{\Sset}{\mathcal S}
\newcommand{\B}{\mathcal B}
\newcommand{\len}{\ell}
\newcommand{\op}{o_{\mathrm{o}}}
\newcommand{\ep}{o_{\mathrm{e}}}
\title{Algebraic and combinatorial proofs of Berkovich and Uncu's conjecture on Capparelli partition inequalities}

{\small 
	\author{ \normalsize  Ernest X. W. Xia\\
		\small  School of Mathematical Sciences\\
		\small	Suzhou University of Science and Technology\\
		\small	Suzhou 215009, Jiangsu, P. R. China\\
		\small Email: \texttt{ernestxwxia@163.com } }
}

\date{}
\begin{document}
\maketitle

	\noindent\textbf{Abstract}.
	Capparelli's partition identities arose from the study of level
	three standard modules for the affine Lie algebra $A_2^{(2)}$.
	The first identity was proved by Andrews, and both identities
	were subsequently proved by Capparelli and independently by
	Tamba and Xie, with refinements due to Alladi, Andrews and Gordon.
	Berkovich and Uncu established companion identities involving
	position-dependent congruence conditions. They further conjectured
	coefficientwise inequalities between the bounded companion
	generating functions and the corresponding Capparelli generating
	functions, and raised the problem of finding an injective proof.
	In this paper, we prove their conjecture in full by two
	independent methods, one algebraic and the other combinatorial.
	The algebraic proof uses finite $q$-series identities and
	coefficientwise comparisons. The combinatorial proof constructs
	explicit injections preserving the size and the numbers of parts
	in each of the two nonzero residue classes modulo three, while
	respecting the prescribed largest-part bounds. These injections answer Berkovich and Uncu's question
	concerning an injective proof of the finite inequalities.

\smallskip


\section{Introduction}\label{sec:intro}

A partition is a finite weakly decreasing sequence
$\lambda=(\lambda_1,\ldots,\lambda_s)$ of positive integers.
Its size is $|\lambda|=\lambda_1+\cdots+\lambda_s$, and its length
is $\len(\lambda)=s$. A partition has distinct parts if no part occurs more than once.
The largest part of the empty partition is defined to be zero.
The empty partition has size zero and is included in every partition
family considered below. For $r=1,2$, define 
\[
c_r(\lambda):=\#\{k:\lambda_k\equiv r\pmod3\}.
\]
We mark $c_2$ by $a$ and $c_1$ by $b$. All generating functions are
understood formally, so no analytic assumption on $q$ is needed.

For $m\in\{1,2\}$, let $\cD_m$ be the family of partitions into distinct
parts with no part equal to $m$ for which consecutive parts $x>y$ satisfy
\[
x-y\ge2,\qquad
x-y\ge4\quad\text{unless}\quad
\begin{cases}
x,y\text{ are consecutive multiples of }3,\ \text{or}\\
x+y\equiv0\pmod6.
\end{cases}
\]

These are the Capparelli partitions relevant to this paper.
Let $D_m(n)$ count the partitions of $n$ in $\cD_m$, and let
$C_m(n)$ count partitions of $n$ into distinct parts not congruent to
$\pm m$ modulo $6$. Capparelli's identities \cite{Capparelli1988,Capparelli95} assert that
\begin{equation}\label{eq:classical}
C_m(n)=D_m(n)\qquad(m=1,2;\ n\ge0).
\end{equation}

The identities arose from Capparelli's work on affine Lie algebras.
Andrews \cite{Andrews94} gave a generating-function proof of the   identity
  $C_1(n)=D_1(n)$, and Capparelli
\cite{Capparelli95}  supplied a combinatorial proof. Tamba and Xie
\cite{TX} independently proved the identities by representation-theoretic
methods. Alladi, Andrews, and Gordon
 \cite{AAG} developed refinements
and generalizations that retain residue-class statistics. These results place \eqref{eq:classical} within the broader
theory of Rogers--Ramanujan type partition identities; see
\cite{AndrewsBook} for general background.

Capparelli's identities have also inspired several companion
identities. For example, Bringmann and Mahlburg \cite{BM2015}
evaluated generating functions for two companions in terms of
Jacobi theta functions and false theta functions.

The companion family $\cA_m$ considered here was introduced by
Berkovich and Uncu \cite{BU} in 2015.
A partition $\lambda$ belongs to $\cA_m$ if its parts are distinct,
\begin{equation}\label{eq:companionres}
\lambda_{2k-1}\not\equiv m\pmod3,\qquad
\lambda_{2k}\not\equiv3-m\pmod3
\end{equation}
whenever the indicated parts exist, and no pair $3\ell+1,3\ell+2$
occurs as consecutive parts. 
They proved that the number of partitions of $n$ in $\cA_m$ is also
$C_m(n)$, together with refinements and bounded generating function
formulas.

The position dependent restrictions have a useful connection with
labelled Ferrers diagrams. Boulet's four-parameter partition identity
\cite{Boulet} provided an earlier framework for alternating row
statistics. Fu and Zeng \cite{FZ} introduced $k$-strict partitions and
used horizontal and vertical dissections of labelled diagrams to give
a unified combinatorial treatment of refined little G\"ollnitz
identities and Capparelli's companion identities. Their work includes
bounded versions of the companion generating functions.

On the Capparelli side, Berkovich and Uncu \cite{BU2019} proved
finite polynomial identities by recurrence relations and recovered
the partition theorems as limiting cases. We compare the generating
polynomials for the two families under a common upper bound on the
largest part.

For $M\ge0$, let $\cD_m(M)$ consist of the partitions in $\cD_m$ whose
largest part is at most $M$, and set
\begin{equation}\label{eq:Gdef}
G_{m,M}(a,b,q):=
\sum_{\lambda\in\cD_m(M)}a^{c_2(\lambda)}b^{c_1(\lambda)}q^{|\lambda|}.
\end{equation}
To preserve the indexing in \cite{BU}, define
\[
b_m(2N):=3N,\qquad b_m(2N+1):=3N+3-m\qquad(N\ge0),
\]
and let $\cA_m(M)$ consist of the partitions in $\cA_m$ with largest
part at most $M$.   The companion polynomial is
\begin{equation}\label{eq:Psidef}
\Psi_{m,L}(a,b,q)=
\sum_{\lambda\in\cA_m(b_m(L))}a^{c_2(\lambda)}b^{c_1(\lambda)}q^{|\lambda|}.
\end{equation}
Thus the two polynomials compared below impose the same upper bound
on the largest part.

For polynomials $U,V$ in specified variables, we write $U\pos V$ if
every coefficient of $U-V$ is nonnegative. In particular,
\[
U(a,b,q)\pos V(a,b,q)
\quad\Longleftrightarrow\quad
[a^ib^jq^n]U\ge[a^ib^jq^n]V
\quad(i,j,n\ge0).
\]
This order is preserved by addition and by multiplication by a
polynomial with nonnegative coefficients.

We use the notation
\[
(a;q)_0:=1,\quad (a;q)_r:=\prod_{j=0}^{r-1}(1-aq^j),\ (r\geq 1)\quad
{\rm and} \quad (a;q)_\infty:=\prod_{j=0}^{\infty}(1-aq^j).
\]
For several parameters, we write
\[
(x_1,\ldots,x_s;q)_n:=\prod_{r=1}^s(x_r;q)_n
\qquad(n\in\NN\cup\{\infty\}).
\]

The refinements in \cite{AAG,BU} give the common coefficientwise limits
\begin{align}
\lim_{L\to\infty}\Psi_{1,L}(a,b,q)
&=\lim_{M\to\infty}G_{1,M}(a,b,q)
=(-aq^2;q^6)_\infty (-bq^4;q^6)_\infty(-q^3;q^3)_\infty,\label{eq:limit1}\\
\lim_{L\to\infty}\Psi_{2,L}(a,b,q)
&=\lim_{M\to\infty}G_{2,M}(a,b,q)
=(-aq^5;q^6)_\infty(-bq;q^6)_\infty(-q^3;q^3)_\infty.\label{eq:limit2}
\end{align}
Berkovich and Uncu \cite{BU} formulated the required finite comparisons as
Conjecture~5.1 and also asked for an injective proof.

\begin{conjecture} [Berkovich and Uncu, Conjecture 5.1, \cite{BU}] \label{conjecture} 
	For every $N\ge0$ and $m\in\{1,2\}$,
	\begin{align}
		\Psi_{m,2N}(a,b,q)&\pos G_{m,3N}(a,b,q),\label{eq:main-even}\\
		\Psi_{m,2N+1}(a,b,q)&\pos G_{m,3N+3-m}(a,b,q).\label{eq:main-odd}
	\end{align}
	Both inequalities hold coefficientwise in all three variables $a,b,q$.
\end{conjecture}

The main purpose  of this paper is to prove   Conjecture
 \ref{conjecture} by algebraic and combinatorial proofs.

 \begin{theorem}\label{thm:main}
 	Conjecture \ref{conjecture} is true. 
 \end{theorem}

 The remainder of this paper is organized as follows. 
Section~\ref{sec:prelim} develops the Gaussian identities, auxiliary
polynomials with the original weights, and coefficient comparisons used
in the algebraic argument.
Section~\ref{sec:algebra} establishes the finite factorizations
and the auxiliary polynomial inequality, completing the algebraic proof.
Section~\ref{sec:comb} introduces the compression rules and the
minimal word decompositions, then gives the direct combinatorial
proof, including its inverse, the bound comparison, a strengthened
inequality, and worked examples.
Section~\ref{sec:conclusion} compares the two methods and discusses
further questions.

\section{Preliminaries}\label{sec:prelim}

  For $0\le k\le n$, the Gaussian coefficient is
\[
\qb{n}{k}{q}:=\frac{(q;q)_n}{(q;q)_k(q;q)_{n-k}}.
\]
More generally,
\[
\qm{n}{k_1,\ldots,k_r}{q}:
=\frac{(q;q)_n}
{(q;q)_{k_1}\cdots(q;q)_{k_r}(q;q)_{n-k_1-\cdots-k_r}}
\]
when every lower argument is nonnegative and their sum is at most $n$.
An invalid Gaussian coefficient is defined to be zero, including
when its upper argument is negative. 

The Gaussian polynomial $\qb{u+v}{u}{q}$ generates partitions with
at most $u$ parts, each at most $v$. In particular, increasing either
side of this rectangle increases the generating polynomial
coefficientwise. This interpretation, including the empty partition,
also shows that each valid Gaussian polynomial has constant term $1$. 
We will repeatedly use the Pascal identity, valid for integers
$n\ge0$ and $0\le k\le n+1$:
\begin{equation}\label{eq:Pascal}
\qb{n+1}{k}{q}
=\qb{n}{k}{q}+q^{n+1-k}\qb{n}{k-1}{q}.
\end{equation}
These standard facts may be found in \cite{AndrewsBook,GR}.

The following Gaussian product linearization appears in
Hou and Zeng \cite[Section~3, (17)]{HZ}.
For $L,i,j\ge0$,
\begin{equation}\label{eq:linear}
\qb{L}{i}{q}\qb{L}{j}{q}
=\sum_{k=0}^{\min(i,j)}q^{(i-k)(j-k)}
\qb{L}{i+j-k}{q}
\qm{i+j-k}{k,i-k,j-k}{q}.
\end{equation}

All partition generating functions retain the weight
$a^{c_2(\lambda)}b^{c_1(\lambda)}q^{|\lambda|}$ from
Section~\ref{sec:intro}. Define, for $N\ge0$,
\begin{align}
F_N(a,b;q)
&:=\sum_{\substack{i,j\ge0\\i+j\le N}}
a^ib^jq^{3i^2+3j^2-i+j}
\qm{N}{i,j}{q^6}(-q^3;q^3)_{N-i-j},\label{eq:F}\\
H_N(a,b;q)
&:=\sum_{\ell=0}^{\lfloor N/2\rfloor}
q^{3\binom{N-2\ell}{2}}\qb{N+1}{2\ell+1}{q^3}
(-aq^2,-bq^4;q^6)_\ell.\label{eq:H}
\end{align}

Set $H_{-1}=0$, $E_0=1$, and, for $N\ge1$,
\begin{equation}\label{eq:E}
E_N(a,b;q):=H_N(a,b;q)+aq^{3N-1}H_{N-1}(a,b;q).
\end{equation}
These are polynomials with nonnegative coefficients. We suppress
the final argument $q$ when it is fixed.  
An expression containing an invalid Gaussian coefficient is interpreted
as zero before any other factor is evaluated. Thus a zero summand
does not require evaluation of a finite product with a negative index.
All finite products that are actually evaluated have nonnegative indices.

The polynomials \(F_N\) and \(H_N\) have the weighted symmetry 
\begin{equation}\label{eq:weighted-sym}
F_N(a,b)=F_N(bq^2,a/q^2),\qquad
H_N(a,b)=H_N(bq^2,a/q^2).
\end{equation}
For $F_N$, interchange $i$ and $j$ in \eqref{eq:F}: the extra
factor $q^{2i-2j}$ from the substituted markers changes
$3i^2+3j^2-i+j$ to $3i^2+3j^2+i-j$.
For $H_N$, the substitution interchanges the two factors
$(-aq^2;q^6)_\ell$ and $(-bq^4;q^6)_\ell$.
Although a substituted marker contains $q^{-2}$, these identities
are polynomial identities after collection of terms.

The recurrence in the following lemma appears in
Berkovich and Uncu \cite[(2.15)]{BU2019}.
Their polynomial $S_N$, defined in equation~(2.13) of that
paper, is precisely our $H_N$.
They established the recurrence using the $q$-Zeilberger
algorithm. For completeness, we give a direct
generating-function proof.

\begin{lemma} \label{lem:Hrec}
For $N\ge3$,
\begin{align}
H_N={}&(1+q^{3N})H_{N-1}
 +(aq^{3N-4}+bq^{3N-2}+abq^{6N-6})H_{N-2}\notag\\
&+abq^{6N-9}(1-q^{3N-3})H_{N-3},\label{eq:Hrec}
\end{align}
with initial values
\begin{equation}\label{eq:Hinitial}
H_0=1,\qquad H_1=1+q^3,\qquad
H_2=(-q^3;q^3)_2+aq^2+bq^4+abq^6.
\end{equation}
\end{lemma}
\begin{proof}
Introduce the formal series
\[
u(z)=\sum_{\ell\ge0}
\frac{(-aq^2,-bq^4;q^6)_\ell z^{2\ell}}
     {(q^3;q^3)_{2\ell+1}},\qquad
\mathcal H(z)=\sum_{N\ge0}\frac{H_Nz^N}{(q^3;q^3)_{N+1}}.
\]
Substitute \eqref{eq:H} and set $s=N-2\ell$. Cancellation
of the Gaussian factorials and Euler's expansion give
\[
\mathcal H(z)=u(z)\sum_{s\ge0}
\frac{q^{3\binom s2}z^s}{(q^3;q^3)_s}
=(-z;q^3)_\infty u(z).
\]
 
 The rearrangement is legitimate in formal power series in $z$,
because only finitely many pairs $(s,\ell)$ contribute to each degree.
The finite products satisfy, for $\ell\ge1$,
\[
(-aq^2;q^6)_\ell (-bq^4;q^6)_\ell
=(1+aq^{6\ell-4})(1+bq^{6\ell-2})
(-aq^2;q^6)_{\ell-1} (-bq^4;q^6)_{\ell-1}.
\]
Comparing coefficients of $z^{2\ell}$, with this identity and
the two denominator factors $1-q^{6\ell}$ and $1-q^{6\ell+3}$,
gives
\begin{align*}
(1-z^2)u(z)
&-(1+q^3+(aq^2+bq^4)z^2)u(q^3z)+(q^3-abq^6z^2)u(q^6z)=0.
\end{align*}
 
 For example, the coefficient from the terms not multiplied by $z^2$
is $(1-q^{6\ell})(1-q^{6\ell+3})$ times the coefficient
of $z^{2\ell}$ in $u(z)$; the other terms provide exactly the preceding
product relation. The constant term  vanishes as well.
Using $$(-z;q^3)_\infty=(1+z)(-q^3z;q^3)_\infty,$$
 we obtain
\begin{align}
(1-z)\mathcal H(z)
&-(1+q^3+(aq^2+bq^4)z^2)\mathcal H(q^3z)+q^3(1-abq^3z^2)(1+q^3z)\mathcal H(q^6z)=0.
\label{eq:Hfunctional}
\end{align}

For $N\ge3$, its coefficient of $z^N$ is
\begin{align*}
0={}&\frac{(1-q^{3N})(1-q^{3N+3})H_N}{(q^3;q^3)_{N+1}}
-\frac{(1-q^{6N})H_{N-1}}{(q^3;q^3)_N}\\
&-\frac{(aq^{3N-4}+bq^{3N-2}+abq^{6N-6})H_{N-2}}
{(q^3;q^3)_{N-1}}
-\frac{abq^{6N-9}H_{N-3}}{(q^3;q^3)_{N-2}}.
\end{align*}
Multiplication by $(q^3;q^3)_{N-1}$ gives \eqref{eq:Hrec}
directly. The initial values follow by evaluating \eqref{eq:H}.
\end{proof}

\begin{lemma} \label{lem:onecolor}
For $N\ge0$,
\begin{equation}\label{eq:onecolor}
H_N(x,0;q)=\sum_{r=0}^{\lfloor N/2\rfloor}
x^rq^{3r^2-r}\qb{N-r}{r}{q^6}(-q^3;q^3)_{N-2r}.
\end{equation}
\end{lemma}
\begin{proof}
Lemma~\ref{lem:Hrec} and the initial case $N=2$ give
\[
H_N(x,0)=(1+q^{3N})H_{N-1}(x,0)
+xq^{3N-4}H_{N-2}(x,0)\quad(N\ge2).
\]
For the right side of \eqref{eq:onecolor}, assume $N\ge2$;
coefficient comparison reduces to
\begin{align}
\qb{N-r}{r}{q^6}(-q^3;q^3)_{N-2r}
={}&(1+q^{3N})\qb{N-r-1}{r}{q^6}(-q^3;q^3)_{N-2r-1}\notag\\
&+q^{3(N-2r)}\qb{N-r-1}{r-1}{q^6}
(-q^3;q^3)_{N-2r}.\label{eq:Trec}
\end{align}

The last term is zero when $r=0$. For $r\ge1$ and $N\ge2r+1$,
Pascal's identity and cancellation of factorials give
\begin{align*}
\qb{N-r}{r}{q^6}
&=\qb{N-r-1}{r}{q^6}
+q^{6(N-2r)}\qb{N-r-1}{r-1}{q^6},\\
(1-q^{6r})\qb{N-r-1}{r}{q^6}
&=(1-q^{6(N-2r)})\qb{N-r-1}{r-1}{q^6}.
\end{align*}
Replace $\qb{N-r}{r}{q^6}$ in the left side of \eqref{eq:Trec}
by the first expression and use
$$(-q^3;q^3)_{N-2r}=(1+q^{3(N-2r)})(-q^3;q^3)_{N-2r-1}.$$

The difference between the two sides becomes
\begin{align*}
q^{3(N-2r)}(-q^3;q^3)_{N-2r-1}
\biggl\{&(1-q^{6r})\qb{N-r-1}{r}{q^6}
-(1-q^{6(N-2r)})\qb{N-r-1}{r-1}{q^6}\biggr\}=0.
\end{align*}
If $N=2r$, the first term on the right of \eqref{eq:Trec}
is zero and the second is one. For $N<2r$, all its terms are zero
under the invalid-Gaussian convention. For $r=0$, it is simply the
product identity $$(-q^3;q^3)_N=(1+q^{3N})(-q^3;q^3)_{N-1}.$$
Both sides of \eqref{eq:onecolor} therefore have the same recurrence
and the same initial values $1,1+q^3$.
\end{proof}

\begin{lemma} \label{lem:kernel}
For $N,i,j\ge0$, define $h_N(i,j)$ by
\[
[a^ib^j]H_N(a,b;q)=q^{3i^2+3j^2-i+j}h_N(i,j).
\]
Then, with $r=i+j-k$,
\begin{equation}\label{eq:kernel}
h_N(i,j)=\sum_{k=0}^{\min(i,j)}q^{6(i-k)(j-k)}
\qm{r}{k,i-k,j-k}{q^6}\qb{N-r}{r}{q^6}
(-q^3;q^3)_{N-2r}.
\end{equation}
In particular, $h_N(i,j)=h_N(j,i)$, all its coefficients are
nonnegative, and it vanishes if $N<2\max(i,j)$.
If $M=\max(i,j)$ and $N\ge2M$, then
\begin{equation}\label{eq:bound}
h_N(i,j)\preceq
\qb{N-M}{i}{q^6}\qb{N-M}{j}{q^6}(-q^3;q^3)_{N-2M}.
\end{equation}
Set $h_N(i,j)=0$ when any of $N,i,j$ is negative.
\end{lemma}
\begin{proof}
The finite $q$-binomial theorem gives
\[
(-xq^2;q^6)_\ell=\sum_{r=0}^\ell
x^rq^{3r^2-r}\qb{\ell}{r}{q^6}.
\]
Use \eqref{eq:H} to expand the left side of \eqref{eq:onecolor},
compare the coefficients of $x^r$, and cancel the common factor
$q^{3r^2-r}$. For all integers $N,r\ge0$, this gives
\begin{equation}\label{eq:kernel-transform}
\sum_{\ell=0}^{\lfloor N/2\rfloor}
q^{3\binom{N-2\ell}{2}}\qb{N+1}{2\ell+1}{q^3}
\qb{\ell}{r}{q^6}
=\qb{N-r}{r}{q^6}(-q^3;q^3)_{N-2r}.
\end{equation}
When $N<2r$, both sides are zero under the zero-summand convention.

The second product has the expansion
$$(-bq^4;q^6)_\ell=\sum_jb^jq^{3j^2+j}\qb{\ell}{j}{q^6}.$$
Consequently,
\[
h_N(i,j)=\sum_{\ell=0}^{\lfloor N/2\rfloor}
q^{3\binom{N-2\ell}{2}}\qb{N+1}{2\ell+1}{q^3}
\qb{\ell}{i}{q^6}\qb{\ell}{j}{q^6}.
\]
Apply  \eqref{eq:linear} with base $q^6$ to the last two
factors. For each $k$, set $r=i+j-k$, take the factors independent
of $\ell$ outside the finite inner sum, and apply
\eqref{eq:kernel-transform}. This proves \eqref{eq:kernel}.
Every summand has $r\ge\max(i,j)$ and can be nonzero only if
$N\ge2r$, proving the support assertion.

For each nonzero term, rectangle containment and product inclusion give
\[
\qb{N-r}{r}{q^6}\preceq\qb{N-M}{r}{q^6},\qquad
(-q^3;q^3)_{N-2r}\preceq(-q^3;q^3)_{N-2M}.
\]
After these replacements, extend the nonnegative sum to all
$0\le k\le\min(i,j)$ and apply  \eqref{eq:linear} backwards,
with upper argument $N-M$ and base $q^6$. This gives \eqref{eq:bound}.
\end{proof}

\begin{corollary}\label{cor:FgeH}
For every $N\ge0$, $F_N(a,b;q)\pos H_N(a,b;q)$.
\end{corollary}
\begin{proof}
After removing the common factor $q^{3i^2+3j^2-i+j}$ from the
coefficients, both remaining expressions are symmetric in $i,j$.
It therefore suffices to take $i\ge j$. If $N<2i$, the coefficient
in $H_N$ vanishes. Otherwise use \eqref{eq:bound}, together with
\[
\qm{N}{i,j}{q^6}=\qb{N}{i}{q^6}\qb{N-i}{j}{q^6},\qquad
\qb{N-i}{i}{q^6}\preceq\qb{N}{i}{q^6},
\]
and $(-q^3;q^3)_{N-2i}\preceq(-q^3;q^3)_{N-i-j}$.
These are exactly the factors in the coefficient of $F_N$.
\end{proof}

\begin{lemma} \label{lem:schur}
For $0\le i<j$ and $N\ge0$,
\begin{equation}\label{eq:schur}
q^2[a^ib^{j-1}]H_N\pos[a^{i-1}b^j]H_N,
\end{equation}
where a coefficient with a negative index is zero.
\end{lemma}

\begin{proof}
For a fixed $\ell\ge0$, set $z=(q^3,q^9,\ldots,q^{6\ell-3})$,
taking $z$ to be the empty alphabet when $\ell=0$,
and let $e_r(z)$ be the elementary symmetric polynomial, with
$e_0=1$ and $e_r=0$ outside $0\le r\le\ell$.
The coefficient of $a^ib^j$ in
$(-aq^2;q^6)_\ell(-bq^4;q^6)_\ell$ is $q^{-i+j}e_i(z)e_j(z)$.
Thus the difference of the two sides in \eqref{eq:schur}, for this
product, is
$
q^{j-i+1}\bigl(e_i(z)e_{j-1}(z)-e_{i-1}(z)e_j(z)\bigr).
$

For $i\ge1$, the conjugate of $\mu=(2^i,1^{j-i-1})$ is
$(j-1,i)$, and the dual Jacobi--Trudi identity gives
\[
e_i(z)e_{j-1}(z)-e_{i-1}(z)e_j(z)
=\det\begin{pmatrix}e_{j-1}(z)&e_j(z)\\e_{i-1}(z)&e_i(z)\end{pmatrix}
=s_\mu(z).
\]
A Schur polynomial is the sum of the monomial weights of
semistandard Young tableaux of its shape, and hence has nonnegative
coefficients; see \cite[Chapter~7]{Stanley}. The specialization of
its variables to positive powers of $q$ preserves this property.
When $i=0$, the difference in parentheses is just $e_{j-1}(z)$.
Multiply by the nonnegative prefactor
$q^{3\binom{N-2\ell}{2}}\qb{N+1}{2\ell+1}{q^3}$ and sum over $\ell$.
\end{proof}

For equal multiplicities, the upper bound \eqref{eq:bound} must be
sharpened by the following termwise comparison.
\begin{lemma}\label{lem:pair}
Let $d\ge1$, $K\ge0$, and $1\le h\le d$, and define 
\[
c_h:=\qm{d+h}{d-h,h,h}{q^6},\qquad
c'_h:=\qm{d+h-1}{d-h,h-1,h}{q^6}.
\]
For $K\ge2h-1$,
\begin{align}
c_h\biggl\{&\qb{d+K}{d+h}{q^6}(-q^3;q^3)_K
-\qb{d+K-h}{d+h}{q^6}(-q^3;q^3)_{K-2h}\biggr\}\notag\\
&\pos q^{3(K-2h+1)}c'_h\qb{d+K-h}{d+h-1}{q^6}
(-q^3;q^3)_{K-2h+1}.\label{eq:pair}
\end{align}
For every $K\ge0$, the expression in braces has nonnegative coefficients.
\end{lemma}
\begin{proof}
If $K<2h$, the subtracted summand has an invalid Gaussian
coefficient and is zero. If $K\ge2h$, rectangle containment and
product inclusion separately compare its two factors with those
of the first summand. This proves nonnegativity in all cases.
We also have
\begin{equation}\label{eq:ccomparison}
c_h=\qb{d}{h}{q^6}\qb{d+h}{h}{q^6}
\pos\qb{d}{h}{q^6}\qb{d+h-1}{h-1}{q^6}=c'_h,
\end{equation}
because the last two factors count partitions in rectangles
$h\times d$ and $(h-1)\times d$.

If $K=2h-1$, the subtracted summand in \eqref{eq:pair} is zero,
whereas the two factors in its first summand have constant term one.
The right side equals $c'_h$, so \eqref{eq:ccomparison} proves this case.
Suppose now that $K\ge2h$. Product inclusion gives
\begin{align*}
&\qb{d+K}{d+h}{q^6}(-q^3;q^3)_K
-\qb{d+K-h}{d+h}{q^6}(-q^3;q^3)_{K-2h}\\
&\quad\pos\biggl\{
\qb{d+K}{d+h}{q^6}-\qb{d+K-h}{d+h}{q^6}
+q^{3(K-2h+1)}\qb{d+K}{d+h}{q^6}\biggr\}
(-q^3;q^3)_{K-2h}.
\end{align*}

Indeed, the first finite product contains all the factors of
$(1+q^{3(K-2h+1)})(-q^3;q^3)_{K-2h}$.
Rectangle containment followed by Pascal's identity yields
\begin{align*}
\qb{d+K}{d+h}{q^6}-\qb{d+K-h}{d+h}{q^6}
&\pos\qb{d+K-h+1}{d+h}{q^6}-\qb{d+K-h}{d+h}{q^6}\\
&=q^{6(K-2h+1)}\qb{d+K-h}{d+h-1}{q^6}.
\end{align*}

Also
\[
\qb{d+K}{d+h}{q^6}\pos\qb{d+K-h}{d+h-1}{q^6}.
\]
The corresponding rectangles have dimensions
$(d+h)\times(K-h)$ and $(d+h-1)\times(K-2h+1)$, and
$K-h\ge K-2h+1$ because $h\ge1$.
Multiply these bounds by $c_h$ and use \eqref{eq:ccomparison}.
The result is bounded below by
\begin{align*}
&(q^{6(K-2h+1)}+q^{3(K-2h+1)})c'_h
\qb{d+K-h}{d+h-1}{q^6}(-q^3;q^3)_{K-2h}\\
&\qquad=q^{3(K-2h+1)}c'_h\qb{d+K-h}{d+h-1}{q^6}
(-q^3;q^3)_{K-2h+1},
\end{align*}
as required.
\end{proof}

\section{Algebraic proof}\label{sec:algebra}
The proof uses finite polynomial identities in the original variables
$a,b,q$. Its central assertion is
\[
F_N(a,b;q)\pos H_N(a,b;q)+aq^{3N-1}H_{N-1}(a,b;q)
\quad(N\ge1),
\]
with $F_0=H_0=1$. We compare the coefficients with multiplicities
$i>j$, $i<j$, and $i=j$ separately. The weighted symmetry
\eqref{eq:weighted-sym} and Lemma~\ref{lem:schur} account for the
different residue weights, while Lemma~\ref{lem:pair} handles the
equal-multiplicity case.

\Needspace{14\baselineskip}
The even identities below are the explicit finite formulas of
\cite{BU}. We derive the odd identities with the same original weights.
\begin{lemma}\label{lem:factor}
For every $N\ge0$, with the final argument $q$ suppressed,
\begin{align}
\Psi_{1,2N}&=F_N(a,b),&G_{1,3N}&=E_N(a,b),\label{eq:id1}\\
\Psi_{2,2N}&=F_N(aq^3,b/q^3),&G_{2,3N}&=E_N(b/q,aq),\label{eq:id2}\\
\Psi_{1,2N+1}&=(1+aq^2)F_N(aq^6,b),&
G_{1,3N+2}&=(1+aq^2)E_N(bq^2,aq^4),\label{eq:id3}\\
\Psi_{2,2N+1}&=(1+bq)F_N(aq^3,bq^3),&
G_{2,3N+1}&=(1+bq)H_N(aq^3,bq^3).\label{eq:id4}
\end{align}
All four pairs are polynomials in $a,b,q$, despite the appearances
of $b/q^3$ and $b/q$ in the substitutions.
\end{lemma}
\begin{proof}
 
Theorem~2.2 of \cite{BU} gives
\begin{align*}
\Psi_{1,2N}
&=\sum_{\substack{i,j\ge0\\i+j\le N}}
a^ib^jq^{3i^2+3j^2-i+j}\qm{N}{i,j}{q^6}(-q^3;q^3)_{N-i-j},\\
\Psi_{2,2N}
&=\sum_{\substack{i,j\ge0\\i+j\le N}}
a^ib^jq^{3i^2+3j^2+2i-2j}\qm{N}{i,j}{q^6}(-q^3;q^3)_{N-i-j}.
\end{align*}

These are precisely the two stated $F_N$ expressions. All exponents
in the second sum are nonnegative, including when $j=0$ or $j=1$.
The polynomial $S$ in \cite[(5.7)]{BU} is $H_N(a,b)$, and the
polynomial $T$ in \cite[(5.8)]{BU} is $H_N(aq^3,b/q^3)$.
Equations~(5.9) and (5.10) of that paper therefore give
\begin{align*}
G_{1,3N}&=H_N(a,b)+aq^{3N-1}H_{N-1}(a,b),\\
G_{2,3N}&=H_N(aq^3,b/q^3)+bq^{3N-2}H_{N-1}(aq^3,b/q^3)
\quad(N\ge1).
\end{align*}

Weighted symmetry replaces $H_N(aq^3,b/q^3)$ by $H_N(b/q,aq)$,
and the second boundary factor is $(b/q)q^{3N-1}$. Thus these
are the stated $E_N$ expressions. At $N=0$, all the even
partition polynomials and both $E_0$ expressions equal one.

Separate companion partitions according to whether they contain
their largest permitted part. This gives
\begin{align}
\Psi_{1,2N+1}&=\Psi_{1,2N}+aq^{3N+2}\Psi_{2,2N},\label{eq:Prec1}\\
\Psi_{2,2N+1}&=\Psi_{2,2N}+bq^{3N+1}\Psi_{1,2N}.\label{eq:Prec2}
\end{align}

For the first identity, a part $3N+1$ is forbidden in the first
position, so the only new largest part is $3N+2$. Removing it
interchanges odd and even positions, and the remaining maximum is
at most $3N$ because the pair $3N+2,3N+1$ is forbidden.
Conversely, any partition in $\cA_2(3N)$ can be preceded by
$3N+2$. For the second identity, remove or insert $3N+1$;
the remainder belongs to $\cA_1(3N)$. The two removed parts
have exactly the original weights displayed above.

We claim that
\begin{equation}\label{eq:Fcontig}
F_N(a,b)+aq^{3N+2}F_N(aq^3,b/q^3)
=(1+aq^2)F_N(aq^6,b).
\end{equation}
For $i\ge1$, coefficient comparison is equivalent to
\begin{equation}\label{eq:Fcoef}
(1-q^{6i})[a^ib^j]F_N
=q^{6i-4}(1-q^{3(N-i-j+1)})[a^{i-1}b^j]F_N.
\end{equation}

Indeed, the second term on the left of \eqref{eq:Fcontig}
contributes $q^{3N+3i-3j-1}[a^{i-1}b^j]F_N$, whereas its
right side contributes $q^{6i}[a^ib^j]F_N+
q^{6i-4}[a^{i-1}b^j]F_N$.
For $i+j\le N$, \eqref{eq:Fcoef} follows by substituting
\eqref{eq:F} into
\begin{align*}
(1-q^{6i})\qm{N}{i,j}{q^6}
&=(1-q^{6(N-i-j+1)})\qm{N}{i-1,j}{q^6},\\
(-q^3;q^3)_{N-i-j+1}
&=(1+q^{3(N-i-j+1)})(-q^3;q^3)_{N-i-j}.
\end{align*}

If $i+j=N+1$, the left side of \eqref{eq:Fcoef} and the
factor $1-q^{3(N-i-j+1)}$ on the right both vanish. For
$i+j>N+1$, both coefficients are zero. The case $i=0$ is immediate.
This proves \eqref{eq:Fcontig}, and then the first odd companion
factorization follows from \eqref{eq:Prec1}.
Substitute $(a,b)\mapsto(b/q,aq)$ into \eqref{eq:Fcontig}.
Weighted symmetry turns its first two terms into
$F_N(aq^3,b/q^3)+bq^{3N+1}F_N(a,b)$ and its last
polynomial into $F_N(aq^3,bq^3)$. This proves the other odd
companion factorization.

The finite identity of Alladi, Andrews, and Gordon \cite{AAG},
recorded in \cite[(5.5)]{BU}, gives the following formula after
replacing its index $N$ by $N+1$:
\begin{equation}\label{eq:J}
G_{1,3N+1}(a,b,q)=\sum_{\ell=0}^{\lfloor(N+1)/2\rfloor}
q^{3\binom{N+1-2\ell}{2}}\qb{N+1}{2\ell}{q^3}
(-aq^2,-bq^4;q^6)_\ell.
\end{equation}

For $N\ge1$, removing a largest part $3N+2$ leaves largest
part at most $3N-2$, so
\begin{equation}\label{eq:Godd1}
G_{1,3N+2}=G_{1,3N+1}+aq^{3N+2}G_{1,3N-2}.
\end{equation}
The initial case $N=0$ gives $G_{1,2}=1+aq^2$ separately.
We prove, for $N\ge1$,
\begin{align}
G_{1,3N+1}+aq^{3N+2}G_{1,3N-2}
&=(1+aq^2)\{H_N(aq^6,b)+bq^{3N+1}H_{N-1}(aq^6,b)\}.
\label{eq:Jidentity}
\end{align}
For this calculation write $P_\ell=(-aq^2,-bq^4;q^6)_\ell$.
The two product relations are
\begin{align}
(1+aq^2)(-aq^8,-bq^4;q^6)_\ell
&=(1+aq^{6\ell+2})P_\ell,\label{eq:Pshift1}\\
bq^{6\ell+4}(1+aq^{6\ell+2})P_\ell
&=P_{\ell+1}-(1+aq^{6\ell+2})P_\ell.\label{eq:Pshift2}
\end{align}

Substituting \eqref{eq:H} into the right side of
\eqref{eq:Jidentity} and using these relations gives
\begin{align*}
\sum_{\ell\ge0}q^{3\binom{N-2\ell}{2}}\biggl\{
&\left(\qb{N+1}{2\ell+1}{q^3}-\qb{N}{2\ell+1}{q^3}\right)
(1+aq^{6\ell+2})P_\ell+\qb{N}{2\ell+1}{q^3}P_{\ell+1}\biggr\}.
\end{align*}
The exponent used for the second part is
\[
3N+1+3\binom{N-1-2\ell}{2}-(6\ell+4)
=3\binom{N-2\ell}{2}.
\]
Shift the index in the $P_{\ell+1}$ sum. The shifted sum starts
at $\ell=1$; its extension to $\ell=0$ contributes zero because
$\qb{N}{-1}{q^3}=0$. Pascal's identity then shows that the full
multiplier of $P_\ell$ is
\begin{align*}
&(1+aq^{6\ell+2})q^{3\binom{N-2\ell+1}{2}}\qb{N}{2\ell}{q^3}
+q^{3\binom{N-2\ell+2}{2}}\qb{N}{2\ell-1}{q^3}\\
&\qquad=q^{3\binom{N-2\ell+1}{2}}\qb{N+1}{2\ell}{q^3}
+aq^{3N+2+3\binom{N-2\ell}{2}}\qb{N}{2\ell}{q^3}.
\end{align*}
Here the exponent differences are
\[
3\binom{N-2\ell+2}{2}-3\binom{N-2\ell+1}{2}=3(N-2\ell+1),
\]
and
\[
6\ell+2+3\binom{N-2\ell+1}{2}
=3N+2+3\binom{N-2\ell}{2}.
\]

The two resulting sums are precisely \eqref{eq:J} at $N$
and $aq^{3N+2}$ times that formula at $N-1$. This proves
\eqref{eq:Jidentity}. By weighted symmetry,
$H_N(aq^6,b)=H_N(bq^2,aq^4)$, and the boundary factor for
$E_N(bq^2,aq^4)$ is $bq^{3N+1}$. This proves the first
odd Capparelli factorization, including the initial case already checked.

It remains to prove the formula for $G_{2,3N+1}$ in \eqref{eq:id4}.
This factorization also follows from \cite[Theorem~2.2]{BU2019}
by extracting the factor $1+bq$ from $(-bq;q^6)_{\ell+1}$
in their finite sum. We include a direct derivation for completeness.

For either value of $m$, the defining largest-part recurrences are
\begin{align}
G_{m,3N+1}&=G_{m,3N}+bq^{3N+1}G_{m,3N-3}
+abq^{6N}G_{m,3N-5},\label{eq:Grec1}\\
G_{m,3N}&=G_{m,3N-1}+q^{3N}G_{m,3N-3},\label{eq:Grec2}\\
G_{m,3N+2}&=G_{m,3N+1}+aq^{3N+2}G_{m,3N-2}.
\label{eq:Grec3}
\end{align}

The first two hold for $N\ge2$, and the third for $N\ge1$.
For \eqref{eq:Grec1}, a partition containing $3N+1$ has either
next part at most $3N-3$, or the exceptional pair
$(3N+1,3N-1)$, whose weight is $abq^{6N}$ and whose
remainder has maximum at most $3N-5$. For \eqref{eq:Grec2},
remove the largest multiple of three; for \eqref{eq:Grec3},
remove $3N+2$. In both cases the stated remainder bounds follow
from the allowed gaps. These are \cite[(5.1)--(5.3)]{BU}.

Substitute \eqref{eq:Grec3} at $N-1$ into \eqref{eq:Grec2},
and then substitute the resulting identity into \eqref{eq:Grec1}.
This gives
\begin{align}
G_{m,3N}&=G_{m,3N-2}+aq^{3N-1}G_{m,3N-5}
+q^{3N}G_{m,3N-3},\label{eq:DK}\\
G_{m,3N+1}&=G_{m,3N-2}+q^{3N}(1+bq)G_{m,3N-3}
+aq^{3N-1}(1+bq^{3N+1})G_{m,3N-5}.
\label{eq:KD}
\end{align}

For $N\ge3$, multiply \eqref{eq:DK} at $N-1$ by $q^{3N}(1+bq)$:
\begin{align*}
q^{3N}(1+bq)G_{m,3N-3}
={}&q^{3N}(1+bq)G_{m,3N-5}
+aq^{6N-4}(1+bq)G_{m,3N-8}\\
&+q^{6N-3}(1+bq)G_{m,3N-6}.
\end{align*}
Equation~\eqref{eq:KD} at $N-1$, multiplied by $q^{3N}$,
expresses the last term as
\begin{align*}
q^{6N-3}(1+bq)G_{m,3N-6}
={}&q^{3N}(G_{m,3N-2}-G_{m,3N-5})-aq^{6N-4}(1+bq^{3N-2})G_{m,3N-8}.
\end{align*}
Thus
\begin{align*}
q^{3N}(1+bq)G_{m,3N-3}
={}&q^{3N}G_{m,3N-2}+bq^{3N+1}G_{m,3N-5}+abq^{6N-3}(1-q^{3N-3})G_{m,3N-8}.
\end{align*}
Substitution into \eqref{eq:KD} yields, for $N\ge3$,
\begin{align}
G_{m,3N+1}={}&(1+q^{3N})G_{m,3N-2}
+(aq^{3N-1}+bq^{3N+1}+abq^{6N})G_{m,3N-5}\notag\\
&+abq^{6N-3}(1-q^{3N-3})G_{m,3N-8}.\label{eq:Krec}
\end{align}

By Lemma~\ref{lem:Hrec}, $(1+bq)H_N(aq^3,bq^3)$
satisfies this same recurrence. For $m=2$, enumeration gives
\begin{align*}
G_{2,1}&=1+bq,\qquad G_{2,4}=(1+bq)(1+q^3),\\
G_{2,7}&=(1+bq)\{(-q^3;q^3)_2+aq^5+bq^7+abq^{12}\}.
\end{align*}
At bound seven, the pairs are
$(5,1),(6,1),(6,3),(7,1),(7,3),(7,5)$ and the only
triple is $(7,5,1)$; single parts, with two excluded, and the empty
partition supply the other terms. The initial values agree with
$(1+bq)H_N(aq^3,bq^3)$ at $N=0,1,2$. The recurrence
therefore proves the last identity in \eqref{eq:id4}.
\end{proof}

\begin{lemma}\label{lem:essential}
For every $N\ge0$,
\begin{equation}\label{eq:essential}
F_N(a,b;q)\pos E_N(a,b;q).
\end{equation}
\end{lemma}
\begin{proof}
The case $N=0$ is immediate. For $N\ge1$, compare the
coefficients of $a^ib^j$ and remove the common factor
$q^{3i^2+3j^2-i+j}$. The assertion becomes
\begin{equation}\label{eq:coefficientgoal}
\qm{N}{i,j}{q^6}(-q^3;q^3)_{N-i-j}
\pos h_N(i,j)+q^{3(N-2i+1)}h_{N-1}(i-1,j).
\end{equation}

The exponent of the second term follows from
\[
3N-1+3(i-1)^2-(i-1)-(3i^2-i)=3(N-2i+1).
\]
If the kernel term is nonzero, $N-1\ge2(i-1)$ and this
exponent is nonnegative. A zero kernel term is simply omitted.
We consider the three possible relations between $i$ and $j$.

\smallskip
\noindent\emph{Case 1: $i>j$.}
If $N<2i-1$, both kernel terms vanish. At $N=2i-1$, the
first vanishes and only $r=i-1$, equivalently $k=j$, survives
in the second kernel. Thus
\[
h_{2i-2}(i-1,j)=\qb{i-1}{j}{q^6},
\]
which is dominated by
\[
\qb{2i-1}{i}{q^6}\qb{i-1}{j}{q^6}(-q^3;q^3)_{i-1-j},
\]
the left side of \eqref{eq:coefficientgoal}, since the two extra
factors have constant term one.
For $N\ge2i$, \eqref{eq:bound} gives
\begin{align*}
h_N(i,j)&\preceq\qb{N-i}{i}{q^6}\qb{N-i}{j}{q^6}
(-q^3;q^3)_{N-2i},\\
h_{N-1}(i-1,j)&\preceq\qb{N-i}{i-1}{q^6}\qb{N-i}{j}{q^6}
(-q^3;q^3)_{N-2i+1}.
\end{align*}

Consequently the required right side is bounded above by
\begin{align}
\qb{N-i}{j}{q^6}(-q^3;q^3)_{N-2i}
\biggl\{\qb{N-i}{i}{q^6}
 +(q^{3(N-2i+1)}+q^{6(N-2i+1)})\qb{N-i}{i-1}{q^6}\biggr\}.
\label{eq:offupper}
\end{align}

Since $i-j\ge1$, the product $(-q^3;q^3)_{N-i-j}$ contains
$(1+q^{3(N-2i+1)})(-q^3;q^3)_{N-2i}$.
Rectangle containment and Pascal's identity give
\begin{align*}
(1+q^{3(N-2i+1)})\qb{N}{i}{q^6}
&\pos\qb{N-i+1}{i}{q^6}
+q^{3(N-2i+1)}\qb{N-i}{i-1}{q^6}\\
&=\qb{N-i}{i}{q^6}
+(q^{6(N-2i+1)}+q^{3(N-2i+1)})\qb{N-i}{i-1}{q^6}.
\end{align*}

The two rectangle comparisons used are
$\qb{N}{i}{q^6}\pos\qb{N-i+1}{i}{q^6}$ and
$\qb{N}{i}{q^6}\pos\qb{N-i}{i-1}{q^6}$.
Multiplying by $\qb{N-i}{j}{q^6}(-q^3;q^3)_{N-2i}$
shows that the left side of \eqref{eq:coefficientgoal} dominates
\eqref{eq:offupper}.

\smallskip
\noindent\emph{Case 2: $i<j$.}
Apply Case~1 with multiplicities $(j,i)$. The left side after
removing its leading monomial, and the first kernel term, are symmetric.
Restoring the leading monomial with multiplicities $(i,j)$ gives
\[
[a^ib^j]F_N\pos[a^ib^j]H_N
+q^{3N+1}[a^ib^{j-1}]H_{N-1}.
\]

To check the boundary exponent explicitly, its kernel exponent is
$3(N-2j+1)$, and
\[
3i^2+3j^2-i+j+3(N-2j+1)
=3N+1+3i^2+3(j-1)^2-i+(j-1).
\]
Lemma~\ref{lem:schur} says that the boundary coefficient here
dominates $q^{3N-1}[a^{i-1}b^j]H_{N-1}$, as required.

\smallskip
\noindent\emph{Case 3: $i=j=d$.}
For $d=0$, both sides of \eqref{eq:coefficientgoal} equal
$(-q^3;q^3)_N$. For $d\ge1$ and $N<2d$, both kernel terms
are zero. Otherwise set $K=N-2d$. Rectangle containment
$\qb{N}{d}{q^6}\pos\qb{d+K}{d}{q^6}$ shows that it suffices
to prove
\begin{equation}\label{eq:diagonalgoal}
\qb{d+K}{d}{q^6}^{\!2}(-q^3;q^3)_K-h_N(d,d)
\pos q^{3(K+1)}h_{N-1}(d-1,d).
\end{equation}
In  \eqref{eq:linear} and \eqref{eq:kernel}, replace
$k$ by $d-h$. With $c_h$ as in Lemma~\ref{lem:pair}, this gives
\begin{align}
&\qb{d+K}{d}{q^6}^{\!2}(-q^3;q^3)_K-h_N(d,d)\notag\\
&\quad=\sum_{h=1}^d q^{6h^2}c_h
\biggl\{\qb{d+K}{d+h}{q^6}(-q^3;q^3)_K
-\qb{d+K-h}{d+h}{q^6}(-q^3;q^3)_{K-2h}\biggr\}.
\label{eq:diagdifference}
\end{align}

The $h=0$ terms cancel, and every displayed brace has nonnegative coefficients.
For $h\ge1$ with $K\ge2h-1$, Lemma~\ref{lem:pair} bounds its
whole summand below by
\[
q^{6h^2+3(K-2h+1)}c'_h\qb{d+K-h}{d+h-1}{q^6}
(-q^3;q^3)_{K-2h+1}.
\]
The exponent is $3(K+1)+6h(h-1)$. In the kernel for
$h_{N-1}(d-1,d)$, the same substitution $k=d-h$ gives
\[
\begin{gathered}
(d-1)+d-k=d+h-1,\qquad(d-1-k,d-k)=(h-1,h),\\
(N-1)-(d+h-1)=d+K-h,\qquad
(N-1)-2(d+h-1)=K-2h+1.
\end{gathered}
\]

It follows that
\begin{equation}\label{eq:exact-pairing}
\sum_{\substack{1\le h\le d\\K\ge2h-1}}
q^{6h^2+3(K-2h+1)}c'_h\qb{d+K-h}{d+h-1}{q^6}
(-q^3;q^3)_{K-2h+1}
=q^{3(K+1)}h_{N-1}(d-1,d).
\end{equation}
The other terms are zero in this kernel and nonnegative in
\eqref{eq:diagdifference}. Summing proves \eqref{eq:diagonalgoal},
and all cases of \eqref{eq:essential} follow.
\end{proof}

We are now ready to present an algebraic proof of Theorem~\ref{thm:main}.

\begin{proof}[Algebraic proof of Theorem~\ref{thm:main}]
For $m=1$ and even index, \eqref{eq:id1} and
Lemma~\ref{lem:essential} immediately give
$\Psi_{1,2N}\pos G_{1,3N}$.
For $m=2$ and even index, substitute $(a,b)\mapsto(b/q,aq)$
into \eqref{eq:essential}. Weighted symmetry gives
\[
F_N(aq^3,b/q^3)=F_N(b/q,aq)\pos E_N(b/q,aq),
\]
which is the desired inequality by \eqref{eq:id2}.
The substitution preserves nonnegative coefficients in the Laurent
polynomial ring, and both sides are polynomials by their partition
interpretations.

For $m=1$ and odd index, use \eqref{eq:essential} at
$(a,b)=(bq^2,aq^4)$, weighted symmetry, and the factor $1+aq^2$:
\[
\Psi_{1,2N+1}=(1+aq^2)F_N(bq^2,aq^4)
\pos(1+aq^2)E_N(bq^2,aq^4)=G_{1,3N+2}.
\]

For $m=2$ and odd index, Corollary~\ref{cor:FgeH} and
\eqref{eq:id4} give
\[
\Psi_{2,2N+1}=(1+bq)F_N(aq^3,bq^3)
\pos(1+bq)H_N(aq^3,bq^3)=G_{2,3N+1}.
\]
All comparisons already use the original weights $a,b,q$.
No final change of variables is needed. At $N=0$, the even
polynomials equal one and the odd polynomials equal $1+aq^2$
for $m=1$ and $1+bq$ for $m=2$.
\end{proof}

\section{Combinatorial proof}\label{sec:comb}
We construct the required injections using colored partitions with
gaps at least two. The compression below relates these partitions to
the weighted Rogers--Ramanujan partitions studied by Alladi and
Berkovich \cite{AB}. Colored partitions also underlie Dousse's
\cite{Dousse2020} connection between the weighted-word versions of
Capparelli's and Primc's identities, established by recurrences and a
bijection.

For the finite inequalities of Theorem~\ref{thm:main}, we require an
injection that preserves size and both residue-class multiplicities
and respects the largest-part bound. We begin by compressing each part
according to its residue class modulo three. The problem then becomes
one of mapping colored partitions with gaps at least two to ordinary
partitions into distinct parts. We separate a minimal colored
partition from even increments, translate its color word into a base
partition by a five-case recursion, and then restore the increments.
A unique normal form makes this construction reversible. Comparing
the maxima of the two bases proves the required finite-bound property.

To define the compression, we use the upright letters
$\mathsf{A},\mathsf{B},\mathsf{E}$ as color
labels, distinct from the original marking variables $a,b$ used
throughout the generating functions. The label
$\mathsf{E}$ denotes an uncolored even part. Define
\begin{equation}\label{eq:compress}
3r\longmapsto (2r)_\mathsf{E},\qquad
3r+1\longmapsto (2r+1)_\mathsf{B},\qquad
3r+2\longmapsto (2r+1)_\mathsf{A}.
\end{equation}

Let $\R$ be the set of colored partitions $\rho$ with gaps at least two such that
even parts have label $\mathsf{E}$, odd parts have label $\mathsf{A}$ or $\mathsf{B}$, adjacent odd
parts differing by two have opposite labels, and a part one, if present,
has label $\mathsf{A}$. Denote the numbers of $\mathsf{A}$ and $\mathsf{B}$ labels by $n_{\mathsf{A}}(\rho)$ and
$n_{\mathsf{B}}(\rho)$. Let $\Sset$ be the set of all ordinary partitions into distinct parts. For
$\pi\in\Sset$, let $\op(\pi)$ and $\ep(\pi)$ count its odd parts in odd and
even positions, respectively, with positions numbered among all parts
in decreasing order.

\begin{lemma}\label{lem:compress}
Compression is a bijection from the unbounded family
$\cD_1$ to $\R$. For $\cD_2$, the same description holds
with a part one forced to have label $\mathsf{B}$. In either case, if the
compressed partition has $i$ labels $\mathsf{A}$ and $j$ labels $\mathsf{B}$, then
\begin{equation}\label{eq:size}
2|\lambda|=3|\rho|+i-j.
\end{equation}
Compression followed by forgetting the forced labels also maps
the unbounded family $\cA_m$ bijectively onto $\Sset$.
The labels are uniquely determined: for $m=1$, odd parts in odd
positions have label $\mathsf{A}$, and
odd parts in even positions have label $\mathsf{B}$; for $m=2$, these labels are
interchanged.
\end{lemma}
\begin{proof}
Write $\iota_c(s)$ for the original part obtained by inflating a compressed
part $s$ with label $c$. The inverse rules are
\[
\iota_{\mathsf E}(2r)=3r,\qquad
\iota_{\mathsf B}(2r+1)=3r+1,\qquad
\iota_{\mathsf A}(2r+1)=3r+2.
\]
Equivalently, $2\iota_c(s)=3s+\sigma(c)$, where
$\sigma(\mathsf A)=1$, $\sigma(\mathsf B)=-1$, and
$\sigma(\mathsf E)=0$. Thus consecutive compressed values $s>t$
with labels $c,c'$ and gap $g=s-t$ inflate to a gap
\begin{equation}\label{eq:inflated-gap}
\iota_c(s)-\iota_{c'}(t)=\frac{3g+\sigma(c)-\sigma(c')}{2}.
\end{equation}

We check the Capparelli conditions in both directions. Compression
is weakly increasing as a function of the original part, and its
only collision is the pair $3r+2,3r+1$. Such a pair has original
gap one and is forbidden. A compressed gap one must join an odd
part to an even part. Formula~\eqref{eq:inflated-gap} gives original
gap one or two. In the gap-two cases the original sum is congruent
to $2$ or $4$ modulo six, and the parts are not both multiples of
three. These cases are forbidden as well. Hence a Capparelli
partition has compressed gaps at least two.

For a compressed gap of two, the two parts have the same parity.
If both labels are $\mathsf{E}$, the original parts are consecutive
multiples of three and differ by three, so the pair is admissible.
If both labels are $\mathsf{A}$ or both are $\mathsf{B}$, the
original gap is again three, but neither part is divisible by
three and their sum is not divisible by six. Such pairs are
therefore forbidden.

The ordered label pairs $(\mathsf{A},\mathsf{B})$ and
$(\mathsf{B},\mathsf{A})$ give original gaps four and two,
respectively. Both are admissible: the former satisfies the
ordinary gap condition, while in the latter case the original
parts have sum divisible by six. Consequently, a compressed
gap of two is admissible precisely when both parts are even
or when both are odd with opposite labels.

  Finally, if $g\ge3$, then
\eqref{eq:inflated-gap} gives an integer at least four, so the
ordinary gap condition holds automatically. This proves exactly
the stated colored gap rules. The original forbidden part $1$ is
the compressed part $1_{\mathsf B}$, and the forbidden part $2$ is
$1_{\mathsf A}$, giving the two smallest-part conditions.

Summing $2\iota_c(s)=3s+\sigma(c)$ over all parts proves
identity \eqref{eq:size}, with $i=c_2(\lambda)$ and
$j=c_1(\lambda)$.

For a companion partition, equality of two compressed values could
only come from $3r+2,3r+1$. These two integers would be consecutive
in the decreasing partition, and that pair is excluded by definition.
  The compressed partition therefore has distinct parts.  The residue restrictions
\eqref{eq:companionres} give exactly the labels specified in the
statement. Conversely, take any partition into distinct parts, assign those labels
to its odd parts, and inflate. For each positive compressed gap,
\eqref{eq:inflated-gap} is a positive integer (its minimum is one),
so the inflated parts are strictly decreasing and retain their
positions. Equal compressed values never occur, so the forbidden
pair cannot occur. The prescribed labels enforce
\eqref{eq:companionres}, and the inverse is unique.
\end{proof}

For a word $w=c_1\cdots c_n$ over $\{\mathsf{A},\mathsf{B},\mathsf{E}\}$,
the order of its letters is the order of the parts from largest to
smallest; in particular, appending a letter prescribes a new smallest
part. Set
\[
b_0(\mathsf{A})=1,\qquad b_0(\mathsf{B})=3,\qquad b_0(\mathsf{E})=2,
\qquad
\begin{array}{c|ccc}
d(c,c')&\mathsf{A}&\mathsf{B}&\mathsf{E}\\\hline
\mathsf{A}&4&2&3\\\mathsf{B}&2&4&3\\\mathsf{E}&3&3&2
\end{array}.
\]

Define its minimal partition $\mu(w)$ by
\begin{equation}\label{eq:minimal}
\mu_n=b_0(c_n),\qquad
\mu_r=\mu_{r+1}+d(c_r,c_{r+1})\quad(1\le r<n),
\end{equation}
with $\mu(\varnothing)=\varnothing$. Let
$W(w)=|\mu(w)|$. For a word $w$, let $n_{\mathsf{A}}(w)$ and
$n_{\mathsf{B}}(w)$ count its letters of the indicated colors.
Let $\overline w$ be the word obtained by interchanging
$\mathsf{A}$ and $\mathsf{B}$ in $w$ and leaving $\mathsf{E}$ unchanged.

\begin{lemma}\label{lem:source-normal}
Every $\rho\in\R$ of length $n$ has a unique representation
\begin{equation}\label{eq:source-normal}
\rho_r=\mu_r(w)+2\alpha_r\quad(1\le r\le n),
\end{equation}
where $w$ is its label word and
$\alpha_1\ge\cdots\ge\alpha_n\ge0$ are integers. Conversely every such pair
$(w,\alpha)$ gives an element of $\R$.
\end{lemma}
\begin{proof}
The matrix $d$ gives the smallest permissible gap for each ordered
pair of labels. Each actual gap differs from this minimum by a
nonnegative even integer. The smallest part similarly exceeds
$b_0(c_n)$ by a nonnegative even integer.
Indeed, setting $\alpha_r=(\rho_r-\mu_r(w))/2$ gives
\[
\alpha_n=\frac{\rho_n-b_0(c_n)}2\ge0,\qquad
\alpha_r-\alpha_{r+1}
=\frac{\rho_r-\rho_{r+1}-d(c_r,c_{r+1})}2\ge0.
\]

All quantities on the right are integers, because $\rho_r$ and
$\mu_r(w)$ have the same prescribed parity. In particular, the
increments may also be recovered directly from the excess gaps:
\[
\alpha_r=\frac{\rho_n-b_0(c_n)}2+
\frac12\sum_{s=r}^{n-1}
\bigl(\rho_s-\rho_{s+1}-d(c_s,c_{s+1})\bigr).
\]
Conversely, a nonnegative weakly decreasing integer sequence $\alpha$ gives
\[
\rho_r-\rho_{r+1}=d(c_r,c_{r+1})+2(\alpha_r-\alpha_{r+1}),
\qquad \rho_n=b_0(c_n)+2\alpha_n.
\]

These formulas preserve the required parities and every minimum gap.
If a part one occurs, it must be the smallest part, and the second
formula forces its label to be $\mathsf A$. Thus the construction
lies in $\R$. The label word is read from $\rho$ and the displayed
formula determines every $\alpha_r$, proving uniqueness. The empty
partition corresponds to the empty word and empty increment sequence.
\end{proof}

 Let $\epsilon(u)=1$ if $u$ ends in $\mathsf{A}$, and
 $\epsilon(u)=0$ otherwise, including when $u$ is empty.
 The following identities will be used to verify that the
 recursive construction preserves size.
 
 \begin{lemma}\label{lem:weights}
 	The minimal sizes satisfy
 	\begin{equation}\label{eq:weight-table}
 		\begin{aligned}
 			W(u\mathsf{A})
 			&=W(\overline u)+2n-1,\\
 			W(u\mathsf{B})
 			&=W(u)+4n-1,\\
 			W(u\mathsf{AE})
 			&=W(u\mathsf{A})+4n-2,\\
 			W(u\mathsf{BE})
 			&=W(u)+6n-5,\\
 			W(u\mathsf{EE})
 			&=W(u)+4n-2+2(n-2)\epsilon(u).
 		\end{aligned}
 	\end{equation}
 	Here $|u|$ is the number of letters in $u$, and $n$ denotes
 	the length of the word on the left-hand side:
 	$n=|u|+1$ in the first two identities and $n=|u|+2$
 	in the last three. In addition, $W(\mathsf{E})=2$.
 \end{lemma}

\begin{proof}
Appending a letter $c$ to a nonempty word ending in $c'$ raises each
old part by
$D(c',c)=b_0(c)+d(c',c)-b_0(c')$ and appends $b_0(c)$. In row and column
order $\mathsf{A},\mathsf{B},\mathsf{E}$, these increments are
\[
\begin{array}{c|ccc}
D(c',c)&\mathsf{A}&\mathsf{B}&\mathsf{E}\\\hline
\mathsf{A}&4&4&4\\\mathsf{B}&0&4&2\\\mathsf{E}&2&4&2
\end{array}.
\]

For the first identity in \eqref{eq:weight-table}, let $c$ be the last letter of the nonempty
word $u$. Interchanging all $\mathsf A,\mathsf B$ leaves every
internal gap unchanged, so every part of $\mu(\overline u)$ differs
from the corresponding part of $\mu(u)$ by
$b_0(\overline c)-b_0(c)$. The displayed table verifies
\[
D(c,\mathsf A)-\bigl(b_0(\overline c)-b_0(c)\bigr)=2
\quad(c=\mathsf A,\mathsf B,\mathsf E).
\]

Consequently, the first $n-1$ parts of $\mu(u\mathsf A)$ are
those of $\mu(\overline u)$ plus two, and its last part is one.
The size increase is $2(n-1)+1=2n-1$, as claimed. Appending
$\mathsf{B}$ adds four to every old part and appends three, giving the
second identity in \eqref{eq:weight-table}. For $u\mathsf{AE}$, appending $\mathsf{E}$ to $u\mathsf{A}$ adds four to
$n-1$ parts and appends two. For $u\mathsf{BE}$, first appending $\mathsf{B}$ and
then $\mathsf{E}$ gives total increase
$4(n-2)+3+2(n-1)+2=6n-5$.
For $u\mathsf{EE}$, the first append adds
$(2+2\epsilon(u))(n-2)+2$, and the second adds $2(n-1)+2$.
The same formulas hold for empty $u$ by direct inspection.
\end{proof}

Lemma~\ref{lem:weights} supplies the size identities needed for
the recursive construction below. We next introduce base partitions
and a decomposition that distinguishes the inverse branches.

Set $\B_0=\{\varnothing\}$. For $n\ge1$, let $\B_n$ consist of partitions $\beta$
with distinct parts such that
\begin{equation}\label{eq:bases}
\beta_1\in\{2n-1,2n\},\qquad
\len(\beta)\ge n,\qquad
\beta_r-\beta_{r+1}\le2\quad(1\le r<n).
\end{equation}
For a partition with at least $r$ parts, let $S_r$ add two to its
first $r$ parts; set $S_0(\varnothing)=\varnothing$.

\Needspace{11\baselineskip}
\begin{lemma}\label{lem:split}
Let $r\ge1$ and let $\eta$ be a partition into distinct parts, with largest part $2r+1$ or
$2r+2$, at least $r$ parts, and gaps at most two between its first
$r$ parts. Exactly one of the following holds:
\begin{enumerate}
\item $\eta\in\B_{r+1}$;
\item $\eta=S_r(\zeta)$ for a unique $\zeta\in\B_r$.
\end{enumerate}
The first case occurs exactly when $\eta$ has at least $r+1$ parts
and $\eta_r-\eta_{r+1}\le2$. For $r=0$, among all partitions into distinct parts
with largest part at most two, including the empty partition, the
corresponding disjoint classes are $\B_1$ and
$\{\varnothing\}=S_0(\B_0)$.
\end{lemma}
\begin{proof}
The stated condition is exactly the additional condition for
$\B_{r+1}$. If it fails, either there are precisely $r$ parts or the
next gap is at least three. Subtract two from the first $r$ parts.
Strictness is retained at the possible boundary, and positivity follows
from $\eta_r\ge(2r+1)-2(r-1)=3$. The new largest part is $2r-1$
or $2r$, and all gaps between its first $r$ parts still satisfy the
required bounds.
Thus it belongs to $\B_r$. Conversely an image under $S_r$ either
has only $r$ parts or has a boundary gap at least three, so it cannot
belong to $\B_{r+1}$. The inverse in the second case is prescribed.
For $r=0$, the partitions into distinct parts with positive largest part at most two
are exactly $\B_1$, leaving the empty partition as the other case.
\end{proof}

We denote the map from color words to base partitions by $\Theta$.
In the recursion below, parentheses denote concatenation of the
listed parts with the following partition.
\begin{lemma}\label{lem:word-bijection}
For every $n\ge0$, there is a bijection
$\Theta:\{\mathsf{A},\mathsf{B},\mathsf{E}\}^n\longrightarrow\B_n$ satisfying
\begin{equation}\label{eq:F-stats}
|\Theta(w)|=W(w),\qquad
\op(\Theta(w))=n_{\mathsf{A}}(w),\qquad
\ep(\Theta(w))=n_{\mathsf{B}}(w).
\end{equation}
Moreover, for $n\ge1$,
\begin{equation}\label{eq:F-top}
\Theta(w)_1=\begin{cases}2n-1,&w\text{ ends in }\mathsf{A},\\
2n,&w\text{ ends in }\mathsf{B}\text{ or }\mathsf{E}.
\end{cases}
\end{equation}
\end{lemma}
\begin{proof}
Define $\Theta(\varnothing)=\varnothing$ and $\Theta(\mathsf{E})=(2)$. For all
remaining words use the following recursion, with $n$ equal to the
length of the word on the left:
\begin{align}
\Theta(u\mathsf{A})&=(2n-1,\Theta(\overline u)),\label{eq:FA}\\
\Theta(u\mathsf{B})&=(2n,2n-1,\Theta(u)),\label{eq:FB}\\
\Theta(u\mathsf{AE})&=(2n,2n-2,\Theta(u\mathsf{A})),\label{eq:FAE}\\
\Theta(u\mathsf{BE})&=(2n,2n-1,S_{n-2}\Theta(u)),\label{eq:FBE}\\
\Theta(u\mathsf{EE})&=(2n,2n-2,S_{n-2}^{\epsilon(u)}\Theta(u)).\label{eq:FEE}
\end{align}
Here $S_r^0$ is the identity and $S_r^1=S_r$. The last three
rules are used only for words ending in $\mathsf{E}$ with length at least two;
their penultimate letter determines the rule. Thus each word has
exactly one applicable rule, and every recursive call shortens it.

We check the construction in three steps.

\smallskip
\noindent\emph{Step 1: the recursion produces a base partition.}
For $n=1$, the rules give
$\Theta(\mathsf A)=(1)$, $\Theta(\mathsf B)=(2,1)$, and
$\Theta(\mathsf E)=(2)$, precisely the three members of $\B_1$.
For $n\ge2$, assume the assertions for shorter words. Rules
\eqref{eq:FA} and \eqref{eq:FB} introduce initial gaps one or two
because a base of order $n-1$ starts with $2n-3$ or $2n-2$.
In \eqref{eq:FAE}, $\Theta(u\mathsf{A})$ starts with $2n-3$.
In \eqref{eq:FBE}, $S_{n-2}\Theta(u)$ starts with $2n-3$ or $2n-2$
when nonempty, and its first $n-2$ parts retain their small gaps.
In \eqref{eq:FEE}, this tail starts with $2n-3$ if $u$ ends in
$\mathsf{A}$, and with $2n-4$ otherwise. These give admissible gaps after
$2n-2$. In \eqref{eq:FEE}, the tail is empty when
$n=2,u=\varnothing$.
Each rule supplies at least $n$ parts. The only gap enlarged by an
$S_{n-2}$ operation is after the first $n$ parts of the completed
partition, where \eqref{eq:bases} imposes no restriction. This
also proves \eqref{eq:F-top}.

\smallskip
\noindent\emph{Step 2: sizes and the two position statistics.}
Relative to the shorter word in \eqref{eq:weight-table}, the five
rules add respectively
\[
2n-1,\quad 4n-1,\quad 4n-2,\quad
(4n-1)+2(n-2),\quad (4n-2)+2(n-2)\epsilon(u)
\]
to the size. These are exactly the five increases in
Lemma~\ref{lem:weights}, and the empty and one-letter cases agree.
Induction proves $|\Theta(w)|=W(w)$.
For the position statistics, observe first that adding two to any
of the indicated parts preserves their parities and positions.
Thus the operations $S_r$ do not change either $\op$ or $\ep$.

Suppose first that $w=u\mathsf{A}$. By induction, the tail
$\Theta(\overline u)$ has position statistics
$(n_{\mathsf B}(u),n_{\mathsf A}(u))$, since interchanging
$\mathsf A$ and $\mathsf B$ interchanges their letter counts.
Inserting the leading part $2n-1$ shifts every tail position by
one, thereby interchanging its two position statistics.
The leading part is odd and occupies the first position.
Consequently,
\[
\op(\Theta(u\mathsf A))=1+n_{\mathsf A}(u),
\qquad
\ep(\Theta(u\mathsf A))=n_{\mathsf B}(u).
\]

For $w=u\mathsf B$ or $w=u\mathsf{BE}$, the two leading parts
are $2n$ and $2n-1$. The second part contributes one to $\ep$,
while inserting two parts preserves the position parity of every
tail part. The possible operation $S_{n-2}$ also preserves both
statistics. Hence, in either case,
\[
\op(\Theta(w))=n_{\mathsf A}(u),
\qquad
\ep(\Theta(w))=1+n_{\mathsf B}(u).
\]

For $w=u\mathsf{AE}$, the two leading parts are even, so neither
contributes to the statistics. Their insertion preserves the
position parity of the tail $\Theta(u\mathsf A)$. Induction gives
\[
\op(\Theta(u\mathsf{AE}))=1+n_{\mathsf A}(u),
\qquad
\ep(\Theta(u\mathsf{AE}))=n_{\mathsf B}(u).
\]
Finally, for $w=u\mathsf{EE}$, both leading parts are even and
the tail is $S_{n-2}^{\epsilon(u)}\Theta(u)$. Therefore,
\[
\op(\Theta(u\mathsf{EE}))=n_{\mathsf A}(u),
\qquad
\ep(\Theta(u\mathsf{EE}))=n_{\mathsf B}(u).
\]

In every case these values are exactly
$n_{\mathsf A}(w)$ and $n_{\mathsf B}(w)$, respectively.
Together with the empty and one-letter cases, this proves the
two position-statistic identities in \eqref{eq:F-stats}.

\smallskip
\noindent\emph{Step 3: the inverse branches are exhaustive and disjoint.}
We now identify all inverse branches. This proves
both surjectivity and injectivity, including disjointness of the images.
The empty base and the three bases of order one are inverted by
\[
\varnothing\mapsto\varnothing,\qquad
(1)\mapsto \mathsf{A},\qquad(2,1)\mapsto \mathsf{B},\qquad(2)\mapsto \mathsf{E}.
\]
\Needspace{5\baselineskip}
Let $n\ge2$ and $\beta\in\B_n$.
\begin{enumerate}
\item[(i)] If $\beta_1=2n-1$, delete that part. The new largest part
is $2n-2$ or $2n-3$, the remaining length is at least $n-1$,
and the first $n-2$ gaps are still at most two. Thus the remainder
belongs to $\B_{n-1}$. Invert it, interchange $\mathsf{A},\mathsf{B}$,
and append $\mathsf{A}$.
This is the inverse of \eqref{eq:FA}.
\item [(ii)] Suppose $\beta_1=2n$ and $\beta_2=2n-1$, and let $\eta$
be the remaining tail. Set $r=n-2$. For $n\ge3$, the top of
$\eta$ is $2n-2=2r+2$ or $2n-3=2r+1$; it has at least
$r$ parts and gaps at most two between those parts. Thus the
hypotheses of Lemma~\ref{lem:split} hold. For $n=2$, the tail is
any partition into distinct parts with largest part at most two, possibly empty,
and the $r=0$ clause applies. The lemma gives exactly two possibilities. If $\eta\in\B_{n-1}$, invert it and
append $\mathsf{B}$. Otherwise write $\eta=S_r\zeta$ with
$\zeta\in\B_r$, invert $\zeta$, and append $\mathsf{BE}$.
These invert \eqref{eq:FB} and \eqref{eq:FBE}.
\item [(iii)] Suppose $\beta_1=2n$ and $\beta_2=2n-2$, again with
tail $\eta$ and $r=n-2$. If $\eta\in\B_{n-1}$, its largest
part must be $2n-3$. Its inverse therefore ends in $\mathsf{A}$; append
$\mathsf{E}$, inverting \eqref{eq:FAE}.
If $\eta$ is empty, then $n=2$ and $\beta=(4,2)$.
The inverse word of $\beta$ is therefore $\mathsf{EE}$.
For $n=2$, the only other possible tail is $(1)$; it belongs to
$\B_1$ and gives the inverse word $\mathsf{AE}$ by the preceding case.
In the remaining cases, $n\ge3$ and the largest part of $\eta$ is either
$2n-4=2r$ or $2n-3=2r+1$. In the even case, the length and small-gap conditions inherited
from $\beta$ show that $\eta\in\B_r$; invert it and append
$\mathsf{EE}$. Its inverse does not end in $\mathsf{A}$, by
\eqref{eq:F-top}.
In the odd case, Lemma~\ref{lem:split} and
$\eta\notin\B_{n-1}$ imply $\eta=S_r\zeta$ with
$\zeta\in\B_r$ having odd largest part. Invert $\zeta$, which
gives a word ending in $\mathsf{A}$, and append $\mathsf{EE}$.
These are precisely the two possibilities in \eqref{eq:FEE}.
\end{enumerate}

The first two parts of $\beta$ distinguish the three outer branches,
and membership in $\B_{n-1}$, followed when necessary by the parity
of the tail's first part, distinguishes all subbranches. Every
recursive inverse is applied to an order $n-1$ or $n-2$ base and
therefore terminates. Substitution into the corresponding forward
rule recovers $\beta$ in each case. Hence the images cover $\B_n$
without overlap, proving both surjectivity and injectivity.
\end{proof}

\begin{lemma}\label{lem:target-normal}
For every partition $\pi$ of length $t$ with distinct parts, there are a unique
integer $n$ with $0\le n\le t$, a unique $\beta\in\B_n$ of length $t$,
and unique nonnegative integers $\alpha_1\ge\cdots\ge\alpha_n$ such that
\begin{equation}\label{eq:target-normal}
\pi=(\beta_1+2\alpha_1,\ldots,\beta_n+2\alpha_n,
       \beta_{n+1},\ldots,\beta_t).
\end{equation}
The empty partition corresponds to $n=0$.
\end{lemma}
\begin{proof}
Let $\pi$ be nonempty of length $t$. Construct the smallest partition $\gamma$ with distinct parts and the same
parity as $\pi$ in every position:
$\gamma_t=1$ or $2$ according as $\pi_t$ is odd or even, and
\[
\gamma_r-\gamma_{r+1}=
\begin{cases}1,&\pi_r,\pi_{r+1}\text{ have opposite parity},\\
2,&\pi_r,\pi_{r+1}\text{ have the same parity}.
\end{cases}
\]

The parity in each position is unchanged. Set
$\delta_r=(\pi_r-\gamma_r)/2$ for $1\le r\le t$.
Every gap of $\pi$ exceeds the corresponding gap of $\gamma$ by an even
nonnegative integer. Therefore
\[
\delta_t=\frac{\pi_t-\gamma_t}{2}\ge0,\qquad
\delta_r-\delta_{r+1}
=\frac{(\pi_r-\pi_{r+1})-(\gamma_r-\gamma_{r+1})}{2}\ge0,
\]
so $\delta$ is a nonnegative weakly decreasing integer sequence. Set $n_0=\lceil\gamma_1/2\rceil$; since
$\gamma_1\le2t$, we have $1\le n_0\le t$. Define
\begin{equation}\label{eq:Durfee}
n=\max\{r:n_0\le r\le t,\ \delta_r\ge r-n_0\},\qquad
h=n-n_0.
\end{equation}

This set is nonempty because $\delta_{n_0}\ge0$. Moreover,
$\delta_r-(r-n_0)$ strictly decreases with $r$, since
$\delta_{r+1}-\delta_r-1\le-1$. The qualifying indices thus form
an initial interval, and $n$ is its unique last index.
If $n<t$, maximality gives $\delta_{n+1}<n+1-n_0=h+1$;
integrality then gives $\delta_{n+1}\le h$.
If $n=t$, the same conclusion holds with $\delta_{t+1}=0$.
Thus
\begin{equation}\label{eq:crossing}
\delta_n\ge h\ge\delta_{n+1}.
\end{equation}

Define 
\[
\alpha_r=\delta_r-h\ (1\le r\le n),\qquad
\beta_r=\begin{cases}\gamma_r+2h,&r\le n,\\\pi_r,&r>n.\end{cases}
\]
The sequence $\alpha$ is a partition with zeros allowed. The first
$n$ parts of $\beta$ have gaps one or two, and
$\beta_1=\gamma_1+2h\in\{2n-1,2n\}$. If $n<t$, strictness at
the junction follows from
\[
\beta_n-\beta_{n+1}
=\gamma_n-\gamma_{n+1}+2(h-\delta_{n+1})>0.
\]
Thus $\beta\in\B_n$ and \eqref{eq:target-normal} holds.

Conversely, suppose \eqref{eq:target-normal} is given. It does not
change the parity word of $\beta$, hence produces the same minimal
partition $\gamma$. Because all gaps between the first $n$ parts of
$\beta$ are the minimal gaps for their parities,
\[
(\beta_r-\gamma_r)/2=h\quad(1\le r\le n),\qquad
h=n-\lceil\gamma_1/2\rceil.
\]

Indeed, $\beta_1\in\{2n-1,2n\}$ and $\beta_1=\gamma_1+2h$ give
$n=\lceil\beta_1/2\rceil=\lceil\gamma_1/2\rceil+h$.
To justify the assertion about the remaining parts, the sequence
$e_r=(\beta_r-\gamma_r)/2$ is nonnegative and weakly decreasing,
by the same minimal-gap argument used for $\delta$. It equals $h$
for $r\le n$, so $e_r\le h$ for $r>n$; in particular $h\ge0$ and
$n\ge n_0$. For the resulting $\pi$, we have
$\delta_n=h+\alpha_n\ge h$, while
$\delta_r=e_r\le h<r-n_0$ for every $r>n$.
Thus \eqref{eq:Durfee} recovers exactly $n$. The formulas then
recover the base $\beta$ and the increment partition $\alpha$ uniquely.
\end{proof}

The goal of the construction is the following structural assertion.
Its restriction to finite bounds will prove Theorem~\ref{thm:main}.

\begin{theorem}\label{thm:compressed}
There is an explicit bijection $\Phi:\R\longrightarrow\Sset$ such that
\begin{equation}\label{eq:invariants}
|\Phi(\rho)|=|\rho|,\qquad
\op(\Phi(\rho))=n_{\mathsf{A}}(\rho),\qquad
\ep(\Phi(\rho))=n_{\mathsf{B}}(\rho),
\end{equation}
and
\begin{equation}\label{eq:max}
\max\Phi(\rho)\le\max\rho.
\end{equation}
\end{theorem}
 A bijection of unbounded classes need
not restrict to a bijection at each bound; property \eqref{eq:max}
ensures that it restricts to the injections required here.

\begin{proof}[Proof of Theorem~\ref{thm:compressed}]
Use Lemma~\ref{lem:source-normal} to write $\rho$ as $(w,\alpha)$,
where $n=|w|$. Set $\beta=\Theta(w)$ and define
\begin{equation}\label{eq:Phi}
\Phi(\rho)=(\beta_1+2\alpha_1,\ldots,\beta_n+2\alpha_n,
                    \beta_{n+1},\ldots).
\end{equation}
The length of $\beta$ is at least $n$, so every indicated
increment is defined. The sequence $\alpha$, extended by zeros after
its $n$th entry, is weakly decreasing. Adding twice this sequence
to the partition $\beta$ with distinct parts preserves strictness. At the possible
junction between its $n$th and $(n+1)$st parts, only the upper part
is increased, so strictness is also preserved there.
Lemmas~\ref{lem:word-bijection} and \ref{lem:target-normal} give the
inverse: extract $(\beta,\alpha)$, recover $w=\Theta^{-1}(\beta)$,
and reconstruct $\rho=\mu(w)+2\alpha$ with the labels $w$.
Thus this is a bijection, not merely an injective rule on a subfamily.

The total sizes satisfy
\[
|\Phi(\rho)|=|\Theta(w)|+2\sum_{r=1}^n\alpha_r
=W(w)+2\sum_{r=1}^n\alpha_r=|\rho|.
\]
Adding even increments preserves each parity and position, so the two
other assertions in \eqref{eq:invariants} follow from
\eqref{eq:F-stats}.
For the maximum bound, assume that $\rho\ne\varnothing$;
the empty case is immediate. Then
\[
\mu_1(w)\ge b_0(c_n)+2(n-1).
\]

If $c_n=\mathsf{A}$, the right side is $2n-1=\beta_1$; if $c_n=\mathsf{B}$,
it is $2n+1>\beta_1=2n$; and if $c_n=\mathsf{E}$, it is
$2n=\beta_1$. Consequently
\[
\max\Phi(\rho)=\beta_1+2\alpha_1
\le\mu_1(w)+2\alpha_1=\max\rho.
\]
\end{proof}

We are now in a position to present a combinatorial proof of Theorem~\ref{thm:main}.

\begin{proof}[Combinatorial proof of Theorem~\ref{thm:main}]
Let $C$ denote compression, let $\tau$ interchange the labels
$\mathsf A,\mathsf B$ while fixing the numerical parts, and let $I_m$
label the odd parts of a partition into distinct parts by the $m$th companion
position rule and then inflate. Define
\[
\mathcal I_1=I_1\circ\Phi\circ C,\qquad
\mathcal I_2=I_2\circ\Phi\circ\tau\circ C.
\]
For $m=1$, compression has image $\R$. For $m=2$, a compressed
part one has label $\mathsf B$, so $\tau$ converts the image into
$\R$. Thus both compositions are defined on the entire required
source family.

Suppose the source has $c_2(\lambda)=i$ and $c_1(\lambda)=j$.
For $m=1$, its compression has label counts $(i,j)$, and \eqref{eq:invariants}
gives $(\op,\ep)=(i,j)$ after applying $\Phi$. The inflation $I_1$
therefore gives exactly $i$ parts congruent to two and $j$ parts
congruent to one modulo three.
For $m=2$, the label interchange changes the counts to $(j,i)$,
so the resulting partition has $(\op,\ep)=(j,i)$. Since $I_2$ uses label
$\mathsf B$ in odd positions and $\mathsf A$ in even positions,
the original residue counts are again $(i,j)$.
In either case, if $\rho=C(\lambda)$ and $\pi$ is the resulting
partition, then $|\pi|=|\rho|$, since $\tau$ does not change size.
Writing $\kappa=\mathcal I_m(\lambda)$, we obtain
\[
2|\kappa|=3|\pi|+i-j=3|\rho|+i-j=2|\lambda|.
\]
This proves preservation of size as well as both residue counts.

Compress a companion image $\kappa$ and forget the forced labels,
obtaining $\pi$. Recover $(\beta,\alpha)$ by
Lemma~\ref{lem:target-normal}, recover $w=\Theta^{-1}(\beta)$ by
the inverse branches, and form $\mu(w)+2\alpha$. For $m=1$,
inflate with the recovered labels. For $m=2$, first undo $\tau$
and then inflate. Every step is prescribed and reverses the forward
construction. Hence both $\mathcal I_m$ are injective (indeed,
they are bijections before largest-part bounds are imposed).

  For $m=1,2$, compression sends a largest-part bound $3N$
  to a bound $2N$, and a largest-part bound $3N+3-m$
  to a bound $2N+1$. The color interchange $\tau$ leaves
  the numerical parts unchanged, and \eqref{eq:max} shows
  that $\Phi$ does not increase the largest part.
  
  Under the companion inflation $I_m$, a largest part $2r$
  becomes $3r$, whereas a largest part $2r+1$ becomes
  $3r+3-m$, since it occupies the first position.
  Thus $\max\pi\le2N$ gives an inflated largest part at most
  $3N$, and $\max\pi\le2N+1$ gives an inflated largest part
  at most $3N+3-m$. Consequently,
  \begin{align*}
  	\max\lambda\le3N
  	&\quad\Longrightarrow\quad
  	\max\mathcal I_m(\lambda)\le3N,\\
  	\max\lambda\le3N+3-m
  	&\quad\Longrightarrow\quad
  	\max\mathcal I_m(\lambda)\le3N+3-m.
  \end{align*}
  The empty partition satisfies both bounds as well.

For fixed $i,j$ and size $s$, each restricted map is therefore an
injection between the finite sets counted by the coefficients of
$a^ib^jq^s$ in the corresponding source and companion polynomials.
This proves \eqref{eq:main-even} and \eqref{eq:main-odd} coefficientwise.
When $N=0$, the even source and target contain only the empty
partition; the odd cases contain the empty partition together with
$(2)$ for $m=1$ or $(1)$ for $m=2$. The construction fixes each of
these one part cases, so the initial bounds require no exception.
\end{proof}

The same injection gives the following strengthening.
\begin{corollary}\label{cor:stronger}
For every $N\ge0$,
\begin{equation}\label{eq:stronger}
\Psi_{2,2N+1}(a,b,q)\pos G_{2,3N+2}(a,b,q).
\end{equation}
\end{corollary}
Thus in this case the source permits largest part $3N+2$, while
the companion image has largest part at most $3N+1$.

\begin{proof}[Combinatorial proof of Corollary~\ref{cor:stronger}]
A Capparelli partition in $\cD_2(3N+2)$ still compresses
to a colored partition bounded by $2N+1$. No restriction on the
label of its largest part is needed by the map. After the color
interchange and $\Phi$, the companion inflation is bounded by
$3N+1$, as in the preceding proof.
\end{proof}

\begin{proof}[Algebraic proof of Corollary~\ref{cor:stronger}]
For $N\ge1$, \eqref{eq:Grec3} and \eqref{eq:id4} give
\begin{align*}
G_{2,3N+2}
&=G_{2,3N+1}+aq^{3N+2}G_{2,3N-2}\\
&=(1+bq)\bigl\{H_N(aq^3,bq^3)
  +aq^{3N+2}H_{N-1}(aq^3,bq^3)\bigr\}\\
&=(1+bq)E_N(aq^3,bq^3),
\end{align*}
where the last equality follows from \eqref{eq:E}.
Applying Lemma~\ref{lem:essential} at $(a,b)=(aq^3,bq^3)$
and using \eqref{eq:id4}, we obtain
\begin{align*}
\Psi_{2,2N+1}(a,b,q)
&=(1+bq)F_N(aq^3,bq^3)\\
&\pos(1+bq)E_N(aq^3,bq^3)=G_{2,3N+2}(a,b,q).
\end{align*}
For $N=0$, both sides of \eqref{eq:stronger} equal $1+bq$.
\end{proof}

\begin{example}\label{ex:full}
Consider the original $m=1$ Capparelli partition
$\lambda=(23,18,13,9,4)$. Its colored compression is
\[
\rho=(15_\mathsf{A},12_\mathsf{E},9_\mathsf{B},6_\mathsf{E},3_\mathsf{B}),\qquad w=\mathsf{AEBEB}.
\]
Here $\mu(w)=(15,12,9,6,3)$, so $\alpha=0$. The recursion gives
\begin{align*}
\Theta(\mathsf{A})&=(1),\qquad \Theta(\mathsf{AE})=(4,2,1),\\
\Theta(\mathsf{AEBE})&=(8,7,S_2(4,2,1))=(8,7,6,4,1),\\
\Theta(\mathsf{AEBEB})&=(10,9,8,7,6,4,1).
\end{align*}

Inflation gives
\[
(23,18,13,9,4)\longmapsto(15,13,12,10,9,6,2).
\]
Both have size $67$, with one part congruent to two and two parts
congruent to one modulo three. The compressed maximum decreases
from $15$ to $10$.

For an example with a nonzero increment, take
$\rho=(19_\mathsf{A},14_\mathsf{E},9_\mathsf{B},6_\mathsf{E},3_\mathsf{B})$ with the same word. Then
$\alpha=(2,1,0,0,0)$ and
\[
\Phi(\rho)=(14,11,8,7,6,4,1).
\]
Inflating the compressed partitions  gives
\[
(29,21,13,9,4)\longmapsto(21,16,12,10,9,6,2),
\]
and both partitions have size $76$.
For the inverse, Lemma~\ref{lem:target-normal} gives
\[
\gamma=(8,7,6,5,4,2,1),\qquad
\delta=(3,2,1,1,1,1,0),\qquad n_0=4.
\]
Here $\delta_5=1\ge5-4$, whereas $\delta_6=1<6-4$, so
$n=5$ and $h=1$. We recover
\[
\beta=(10,9,8,7,6,4,1),\qquad \alpha=(2,1,0,0,0).
\]

Applying inverse branch~\textup{(ii)} in the proof of
Lemma~\ref{lem:word-bijection}, we remove $(10,9)$:
its tail $(8,7,6,4,1)$ belongs to $\B_4$, so the last letter is $\mathsf{B}$.
For that tail, removing $(8,7)$ leaves $(6,4,1)\notin\B_3$;
subtracting two from its first two parts gives $(4,2,1)\in\B_2$,
so the preceding suffix is $\mathsf{BE}$. Finally $(4,2,1)=\Theta(\mathsf{AE})$.
Thus the recovered word is $\mathsf{AEBEB}$, which reconstructs precisely
$\rho=(19_\mathsf{A},14_\mathsf{E},9_\mathsf{B},6_\mathsf{E},3_\mathsf{B})$.
\end{example}

\begin{example}\label{ex:m2}
For $m=2$, take $\lambda=(14,8,1)$. Its compression is
$(9_\mathsf{A},5_\mathsf{A},1_\mathsf{B})$. Interchanging the two colors gives
\[
\rho=(9_\mathsf{B},5_\mathsf{B},1_\mathsf{A}),\qquad w=\mathsf{BBA},\qquad
\mu(w)=(7,3,1),\qquad \alpha=(1,1,0).
\]

The recursion gives
\[
\Theta(\mathsf{BBA})=(5,\Theta(\mathsf{AA}))=(5,3,\Theta(\mathsf{B}))=(5,3,2,1),
\]
and hence $\Phi(\rho)=(7,5,2,1)$.
Under the $m=2$ inflation, odd parts in odd positions have color $\mathsf{B}$
and those in even positions have color $\mathsf{A}$. Therefore, 
\[
(14,8,1)\longmapsto(10,8,3,2).
\]
Both partitions have size $23$, two parts congruent to two modulo
three, and one part congruent to one modulo three.
\end{example}

\section{Conclusion and further directions}\label{sec:conclusion}
We have given algebraic and direct combinatorial proofs of
Theorem~\ref{thm:main}, retaining size and both residue class
statistics for every finite bound in Berkovich and Uncu's conjecture \cite{BU}.
The algebraic proof rests on the nonnegative expansion
\eqref{eq:kernel}, its upper bound \eqref{eq:bound}, and the
exact index matching \eqref{eq:exact-pairing}. The combinatorial
proof separates a minimal colored partition from its even increments, applies
the recursion \eqref{eq:FA}--\eqref{eq:FEE}, and recovers the
increments by the unique normal form of
Lemma~\ref{lem:target-normal}. The maximum comparison then gives
bounded injections, including Corollary~\ref{cor:stronger}.

The two proofs describe different aspects of the finite excess.
The algebraic argument gives explicit coefficient bounds, whereas
the bijection characterizes the image algorithmically: a companion
partition is in a given bounded image precisely when its unique
inverse satisfies that source bound. An intrinsic description of
this complement, directly in terms of the companion partition,
would clarify which coefficients of the differences vanish and
which are strictly positive.

Another question is to relate the auxiliary expansion
\eqref{eq:kernel} to the recursively constructed base partitions. In particular, it
would be useful to interpret the shifted index in the equal-multiplicity
case directly through the inverse branches of $\Theta$. Such an
interpretation could produce more explicit positive expressions for
the bounded differences.

Finally, the labelled-diagram and $k$-strict framework of
Fu and Zeng \cite{FZ} suggests analogous finite comparisons for
other position-dependent partition families. The present methods
indicate two requirements for such extensions: compatible nonnegative
coefficient expansions and reversible constructions with a controlled
largest part. Establishing these properties remains a separate problem
for each proposed family.

\section*{Statements and Declarations}

\noindent{\bf Funding}. 
This work was supported by the National Natural Science Foundation
of China (Grant No.~12371334) and the Qinglan Project of Jiangsu Province. \\

\noindent\textbf{Competing Interests}. 
The author  declares that she  has no conflict of interest. \\

\noindent\textbf{Data Availability}. 
Data sharing is not applicable to this article as no datasets were generated
or analyzed during the current study.

\medskip
\noindent\textbf{Declaration of AI usage.}
During the development of this work, the author used generative AI tools to help explore possible proof strategies and to assist with language editing and proofreading. All mathematical arguments presented in the manuscript were written, refined, and independently verified by the author, who takes full responsibility for the manuscript’s final content.

\end{document}